\documentclass[11pt,a4paper,reqno]{amsart}
\usepackage[T1]{fontenc}
\usepackage[utf8]{inputenc}
\usepackage{lmodern,amssymb,mathtools,microtype,booktabs,needspace}
\usepackage[colorlinks=true,linkcolor=black,citecolor=blue,urlcolor=blue,pagebackref=true]{hyperref}
\numberwithin{equation}{section}
\newtheorem{theorem}{Theorem}[section]
\newtheorem{proposition}[theorem]{Proposition}
\newtheorem{lemma}[theorem]{Lemma}
\newtheorem{corollary}[theorem]{Corollary}
\newcommand{\R}{\mathbb R}\newcommand{\Q}{\mathbb Q}
\newcommand{\Z}{\mathbb Z}\newcommand{\T}{\mathbb T}
\newcommand{\Acal}{A_{\mathrm T}}\newcommand{\Ccal}{\mathcal C}
\newcommand{\supp}{\operatorname{supp}}\newcommand{\TV}{\mathrm{TV}}
\newcommand{\distT}[1]{\lVert #1\rVert_{\T}}\newcommand{\dd}{\,d}
\allowdisplaybreaks[1]
\newenvironment{aiuse}
{\par\medskip\noindent\textbf{Declaration of AI Use.}\enspace\ignorespaces}
  {\par\medskip}
\newenvironment{acknowledge}
{\par\medskip\noindent\textbf{Acknowledgement}\enspace\ignorespaces}
  {\par\medskip}
\title[Lovász Theta]{Sharp regularity of Lovász theta numbers and periodic Turán constants}
\date{}
\author[X. Jin]{Xishen Jin}
\address{\textnormal{XiShen Jin}, Department of Mathematics, 
  Renmin University of China, 59 ZhongGuanCun Street, Beijing 100872, China}
\email{\href{mailto:jinxishen@ruc.edu.cn}{jinxishen@ruc.edu.cn}}

\begin{document}

\begin{abstract}
Let $F(p/q)$ be the Lov\'asz theta number of the fraction graph $E_{p/q}$.
For $p/q>2$, we identify $F(p/q)$ with the reciprocal of the periodic
Tur\'an constant at $q/p$. By Ivanov's continuity theorem, $F$ extends
continuously to $[2,\infty)$, answering a question of Schrijver and Polak. Near each reduced rational $p/q>2$, we determine the leading terms of $F(p/q+\delta)-F(p/q)$ and $F(p/q)-F(p/q-\delta)$ as $\delta\downarrow0$, obtaining exponents $1+2/p$ and $1-2/p$ with explicit positive coefficients; in particular, this confirms Polak's prediction that the right derivative vanishes and the left derivative is infinite. On each interval $[2,R]$ with $R>2$,
the optimal uniform H\"older exponent is $1-2/P$, where $P$ is the
smallest numerator of a reduced fraction in $(2,R]$. We also derive
corresponding estimates for the periodic Tur\'an constant and one-sided
bounds for Shannon capacity at points of equality in the Lov\'asz bound.
\end{abstract}
\maketitle

\section{Introduction}\label{sec:intro}
In Shannon's model of zero-error communication \cite{Shannon56}, a finite simple graph $G=(V,E)$ records which pairs of input symbols can be confused: an independent set is a zero-error code for one use of the channel, while $n$ uses are governed by the strong power $G^{\boxtimes n}$, in which two distinct words are adjacent whenever their entries are equal or adjacent in every coordinate. Writing $\alpha(G)$ for the independence number, we work with the nonlogarithmic Shannon capacity
    \begin{equation}\label{eq:capacity-definition}
     \Theta(G)=\sup_{n\ge1}\alpha(G^{\boxtimes n})^{1/n},
    \end{equation}
    so that the usual zero-error rate is $\log_2\Theta(G)$.

Computing $\Theta(G)$ is notoriously difficult, even for small odd cycles. Lov\'asz \cite{Lovasz79} introduced the theta number
\begin{equation}\label{eq:sdp}
 \vartheta(G)=\max\left\{\sum_{u,v\in V}X_{uv}:
 \begin{array}{l}
 X\succeq0,\quad \operatorname{tr}X=1,\\
 X_{uv}=0\quad\text{if }uv\in E
 \end{array}\right\}
\end{equation}
as an upper bound, where $X$ ranges over real symmetric positive semidefinite matrices ($X\succeq0$). Because $\vartheta$ is multiplicative under the strong product and dominates $\alpha$, one has $\alpha(G)\le\Theta(G)\le\vartheta(G)$; for the five-cycle, this already yields $\Theta(C_5)=\vartheta(C_5)=\sqrt5$.

In this paper, we study how the theta number varies along a family of graphs that includes all cycles of length at least four.
For integers $p\ge2q\ge2$, let $E_{p/q}$ be the graph on $\Z_p$ in which
distinct vertices $i,j$ are adjacent when
\[
 |i-j|_p<q,\qquad |k|_p=\min_{\ell\in\Z}|k-\ell p|.
\]
Following \cite{DBZ24}, we call $E_{p/q}$ a \emph{fraction graph}; its complement is the circular complete graph $K_{p/q}$, and $q=2$ recovers $E_{p/2}=C_p$ for $p\ge4$.
Since the homomorphism order of circular complete graphs implies that
$\vartheta(E_{p/q})$ depends only on the ratio $p/q$ \cite{BPT13,DBZ24},
we may define
\[
 F(p/q)=\vartheta(E_{p/q}).
\]
The same order implies that $F$ is nondecreasing on
$\Q\cap[2,\infty)$. Moreover,
    \begin{equation}\label{eq:elementary}
     2\le F(r)\le r,\qquad F(m)=m\quad(m\in\Z,\ m\ge2),
    \end{equation}
    where the upper bound comes from the fractional clique cover assigning weight $1/q$ to each of the $p$ cyclic translates of a $q$-clique, $F(m)=m$ holds because $E_{m/1}$ is edgeless, and the lower bound follows from monotonicity together with $F(2)=2$.

Although Bachoc, P\^echer and Thi\'ery \cite{BPT13} found an explicit formula for $F(p/q)$, the continuity of $F$ on $\Q\cap[2,\infty)$ remained unclear. In a lecture at Building Bridges~II in Budapest on 4 July 2018, Schrijver \cite[p.~3]{Schrijver18a} asked whether $F$ is continuous while presenting joint work with Polak. For the same family of graphs, denoted by
$C_{k,n}=E_{n/k}$ in his lecture, he also asked whether Shannon
capacity is continuous as a function of $n/k$. Both questions appear
in his Oberwolfach report \cite[p.~3005]{Schrijver18b}.

Polak and Schrijver proved continuity at the integers
\cite[Chapter~9]{Polak19}. In his thesis, Polak pointed out that
continuity at noninteger rational points remained open even for the
theta number \cite[pp.~12, 113, 120]{Polak19}.
In 2023, Buys \cite{Buys23} announced a joint result with de Boer and
Zuiddam on right continuity and asked about left continuity for a wider
class of graph parameters. In their paper, de Boer, Buys and Zuiddam
\cite[Theorems~3.7 and~3.14]{DBZ24} proved that $F$ is right-continuous
at every rational point and admits an extension that is continuous at
every irrational point. They explicitly asked whether $F$ is left-continuous at noninteger rational points \cite[Remark~3.11]{DBZ24}. Regarding the rate of approach from each side, numerical experiments led Polak \cite[Section~9.3, p.~120]{Polak19} to predict that the left derivative is $+\infty$ and the right derivative vanishes at every rational $p/q>2$.

To establish continuity, we connect $F$ to an extremal problem in harmonic analysis. Equip $\T=\R/\Z$ with normalized Lebesgue measure and use the Fourier convention
\[
 \widehat f(n)=\int_{\T}f(x)e^{2\pi inx}\dd x,
 \qquad n\in\Z.
\]
A continuous real even function is positive definite exactly when
$\widehat f(n)\ge0$ for all $n\in\Z$.
For any real $h\in(0,1/2)$, the \emph{periodic Tur\'an constant} is defined by
    \begin{equation}\label{eq:turan-definition}
     \Acal(h)=\sup\left\{\int_{\T}f(x)\dd x:
     \begin{array}{l}
     f\in C(\T)\text{ is real, even and positive definite},\\
     f(0)=1,\quad \supp f\subseteq[-h,h]
     \end{array}\right\},
    \end{equation}
    where $f(0)=1$ fixes the normalization and no pointwise sign condition is imposed away from zero.

For rational $h$, Gorbachev and Manoshina \cite{GM01,GM04} reduced \eqref{eq:turan-definition} to a finite linear program, explicit extremal formulas were derived by Ivanov and Rudomazina \cite{IR05} and Ivanov, Gorbachev and Rudomazina \cite{IGR05}, and continuity of $\Acal$ was established by Ivanov \cite{Ivanov06}. See Ivanov and Ivanov \cite{II10} for an exposition of these results and their extremizers, and R\'ev\'esz \cite{Revesz11} for a broader survey on locally compact abelian groups.

Our first theorem identifies the two extremal values and describes how
to pass from an optimizer in either problem to one in the other.

\begin{theorem}[The theta--Tur\'an correspondence]\label{thm:bridge}
For integers $p>2q\ge2$,
\begin{equation}\label{eq:bridge}
 \Acal(q/p)=\frac{\vartheta(K_{p/q})}{p}
           =\frac1{\vartheta(E_{p/q})}.
\end{equation}
The function $F$ has a unique continuous extension to $[2,\infty)$,
given by
\begin{equation}\label{eq:real-bridge}
 F(r)=\frac1{\Acal(1/r)}\quad(r>2),\qquad F(2)=2.
\end{equation}
At rational parameters, sampling an extremal Tur\'an function gives an
optimal positive definite kernel for $K_{p/q}$.
Conversely, triangular interpolation of an optimal kernel gives an
extremal Tur\'an function.
\end{theorem}

The proof combines the positive definite formulation of theta for Cayley graphs \cite[Theorem~2]{DdLV14} with the finite reduction of Gorbachev and Manoshina \cite{GM01,GM04} (see also \cite[equation~(13)]{II10}). Crucially, the finite Tur\'an problem computes the theta number of the \emph{complement} $K_{p/q}$ up to the factor $p$, so the product formula for complementary vertex-transitive graphs yields the reciprocal in \eqref{eq:bridge}. Together with Ivanov's continuity theorem \cite{Ivanov06} (see also \cite[Theorem~2]{II10}), this answers Schrijver's question for the theta number and settles the case of $\vartheta$ in \cite[Remark~3.11]{DBZ24}. Our argument leaves open
left continuity of Shannon capacity at noninteger rational points
and convergence from below in the asymptotic spectrum distance
\cite[Problem~7.1]{DBZ24}.

We next determine the leading term on each side of a rational parameter.

\begin{theorem}[Sharp asymptotics at rational parameters]\label{thm:sharp}
Let $r_0=p/q>2$ be in lowest terms.
With the positive constants $K_{p,q}^{+},K_{p,q}^{-}$ given in \eqref{eq:K},
we have
\begin{align}
 F(r_0+\delta)&=F(r_0)+K_{p,q}^+\delta^{1+2/p}
+o(\delta^{1+2/p}),\label{eq:mainplus}\\
 F(r_0-\delta)&=F(r_0)-K_{p,q}^-\delta^{1-2/p}
+o(\delta^{1-2/p})\label{eq:mainminus}
\end{align}
as $\delta\downarrow0$ through arbitrary positive real values.
In particular,
\begin{equation}\label{eq:derivatives}
 F'_+(p/q)=0,\qquad F'_-(p/q)=+\infty.
\end{equation}
\end{theorem}

The limits in \eqref{eq:derivatives} confirm the prediction in
\cite[p.~120]{Polak19}. The exponents depend only on the reduced numerator $p$---for instance, $1\pm 2/m$ at an integer $m\ge3$, and $7/5$ and $3/5$ at $5/2$---whereas the leading coefficients depend on both $p$ and $q$.

After the submission of the present paper, the author became aware of
independent related work by Rudd \cite{Rudd26}, which also establishes
the continuous extension and the leading one-sided asymptotics at
rational parameters. The two approaches are different: Rudd employs
infinite-product and Fourier-analytic methods, while the present paper
uses weighted-sum asymptotics for the exact finite formulas.

Because the remainders in Theorem~\ref{thm:sharp} depend on the center $p/q$, the local expansions alone do not yield a uniform bound on a given interval. Each left-sided expansion does, however, cap the admissible uniform H\"older exponent, and our next theorem shows that the smallest of these caps is in fact attained.

\begin{theorem}[Optimal uniform H\"older exponent]\label{thm:uniform}
For $R>2$, put
\[
 N_R=\left\lceil\frac1{R-2}\right\rceil,\qquad
 P_R=2N_R+1,\qquad a_R=1-\frac2{P_R}.
\]
There is a constant $C_R<\infty$ such that
\begin{equation}\label{eq:holder-intro}
 |F(r)-F(s)|\le C_R |r-s|^{a_R}\qquad (r,s\in[2,R]).
\end{equation}
Moreover, no larger exponent can hold uniformly for all pairs in this
interval, so
\[
 \max\{\alpha\in(0,1]: F\in C^{0,\alpha}([2,R])\}
 =1-\frac{2}{2\lceil 1/(R-2)\rceil+1}.
\]
\end{theorem}

Here $P_R$ is the smallest numerator of a reduced fraction in $(2,R]$, so the optimal exponent equals $1/3$ for all $R\ge3$, $3/5$ for $5/2\le R<3$, and $5/7$ for $7/3\le R<5/2$. Although this exponent approaches $1$ as $R\downarrow2$, no nondegenerate interval admits a Lipschitz bound. Locally, the optimal uniform H\"older exponent is $1-2/p$ near a reduced rational $p/q>2$, whereas near an irrational point every exponent below $1$ holds on a sufficiently small (exponent-dependent) neighborhood (Corollary~\ref{cor:neighborhood}).


To prove Theorem~\ref{thm:sharp}, we evaluate the formula of Bachoc, P\^echer and Thi\'ery along the two sequences of Farey neighbors of $p/q$. A recurrence for successive Fourier coefficients recasts $F$ as a ratio of two sums sharing the same positive weights, whose leading integral terms recover $F(p/q)$. Extracting the next term requires evaluating both sums to $o(1)$ accuracy, which we do by matching each sum against its integral near every zero of the sine factor in the weights: neither the internal zeros nor the right endpoint produce a constant-order discrepancy, leaving only a contribution from the left endpoint in the numerator. Passing from Farey neighbors to arbitrary real increments then follows by monotonicity.


For Theorem~\ref{thm:uniform}, we view an optimal nonnegative kernel as a measure on $\T$ whose support, apart from an atom at $0$, lies at distance at least $1/r$ from $0$. To compare $F(r)$ with $F(s)$ for $s<r$, we widen this gap to $1/s$ using position-dependent translation weights that push mass strictly outward at the endpoints of the gap while turning each Fourier coefficient into a convex combination of the original ones. The order of $1/r$ in $\T$ governs which convex combinations of characters are available and thereby pins down the critical exponent. Removing the residual mass inside the enlarged gap and restoring positive definiteness with a small atom at $0$ (a device related to \cite{Mavroudis13}) then yields the desired bound.

The paper is organized as follows.  In Section~\ref{sec:bridge}, we prove Theorem~\ref{thm:bridge} and
derive a deficit identity. In Sections~\ref{sec:finite} and~\ref{sec:sharp},
we develop the finite formulas and prove Theorem~\ref{thm:sharp}.
Section~\ref{sec:holder} contains the proof of Theorem~\ref{thm:uniform}
and the local regularity results. In Section~\ref{sec:consequences},
we derive the corresponding Tur\'an expansions, evaluate the constants
in two examples and obtain bounds for Shannon capacity.

\begin{aiuse}
The author formulated the problem and identified its motivation without AI assistance. AI tools (ChatGPT\&Gemini) were used primarily for language editing and improving mathematical exposition with limited assistance in checking selected technical details of proofs. The
author has reviewed all AI-assisted content and takes full responsibility for the correctness
and final content of the manuscript.
\end{aiuse}

\begin{acknowledge}
    After the present paper was submitted to a journal on Dec 13, the author became
aware of independent related work by Tavis Rudd. The two works were
developed independently and employ different approaches. The author
thanks Rudd for helpful correspondence.
\end{acknowledge}

\section{The correspondence with the periodic Tur\'an problem}\label{sec:bridge}
For a finite real even measure $\mu$ on $\T$, we use the convention
\[
 \widehat\mu(n)=\int_{\T}e^{2\pi inx}\dd\mu(x),\qquad n\in\Z.
\]
We call $\mu$ positive definite when all these coefficients are nonnegative.
For a continuous positive definite function $f$, the Fej\'er means at
zero converge to $f(0)$. Since the Fourier coefficients are nonnegative,
monotone convergence gives $\sum_n\widehat f(n)=f(0)$. We may therefore
sample the Fourier series term by term.

For a circulant graph on $\Z_p$, averaging a feasible matrix in
\eqref{eq:sdp} over all cyclic translations preserves feasibility and the
objective value. The averaged matrix has the form
\[
 X_{ij}=\frac1p b_{i-j},\qquad b_0=1,\qquad b_j=b_{-j}.
\]
The eigenvalues of this matrix are $D_b(k)/p$, where
\[
 D_b(k)=\sum_{j\in\Z_p}b_je^{2\pi ijk/p},\qquad k\in\Z_p.
\]
The objective value is $\sum_jb_j$, in agreement with the cyclic
case of \cite[Theorem~2]{DdLV14}.

For $K_{p/q}$, the edge constraints give $b_j=0$ when $|j|_p\ge q$.
Hence
\begin{equation}\label{eq:Lambda}
 \begin{split}
 \vartheta(K_{p/q})=\Lambda_{p,q}:=
 \max\biggl\{1+2\sum_{j=1}^{q-1}b_j:\
 1+2\sum_{j=1}^{q-1}b_j\cos\frac{2\pi jk}{p}\ge0
 \quad(k\in\Z_p)\biggr\}.
 \end{split}
\end{equation}
Here, $b_1,\ldots,b_{q-1}$ are real and may have either sign.
In the notation of \cite[equation~(12)]{II10}, $\Lambda_{p,q}$ is the
discrete Fej\'er extremum $\lambda(q,p)$. We give the sampling argument
for the reduction in \cite{GM01,GM04} to make explicit how it acts on
extremizers.

\begin{proof}[Proof of Theorem~\ref{thm:bridge}]
Let $f$ be admissible in \eqref{eq:turan-definition} for $h=q/p$,
and put $b_j=f(j/p)$. By continuity and the support condition,
$f(\pm q/p)=0$. Since positive definiteness gives
$(b_{i-j})_{i,j\in\Z_p}\succeq0$, the kernel $b$ is feasible in
\eqref{eq:Lambda}. Averaging the Fourier series over the grid retains
exactly the frequencies divisible by $p$, so
\begin{equation}\label{eq:sampling-average}
 \frac1p\sum_{j=0}^{p-1}f(j/p)
 =\sum_{\ell\in\Z}\widehat f(\ell p)
 \ge\widehat f(0)=\int_{\T}f.
\end{equation}
Consequently, $\Acal(q/p)\le\Lambda_{p,q}/p$.

Conversely, let $b$ be a feasible even cyclic kernel in \eqref{eq:Lambda},
extended by $b_j=0$ for $|j|_p\ge q$. With $\distT{x}$ denoting the
distance from $x$ to zero on $\T$, we define
\begin{equation}\label{eq:hat}
 h_p(x)=(1-p\distT{x})_+,
 \qquad f_b(x)=\sum_{j=0}^{p-1}b_jh_p(x-j/p).
\end{equation}
At the grid points, $h_p(j/p)=\mathbf1_{\{j=0\}}$, so that
$f_b(j/p)=b_j$ and, in particular, $f_b(0)=1$.
Since each nonzero triangular term is supported within distance $1/p$
of its center, $\supp f_b\subseteq[-q/p,q/p]$. Moreover,
\begin{equation}\label{eq:hat-fourier}
 \widehat h_p(n)=\frac1p
 \left(\frac{\sin(\pi n/p)}{\pi n/p}\right)^2\ge0,
 \qquad \widehat f_b(n)=\widehat h_p(n)D_b(n)\ge0.
\end{equation}
Here, we interpret the quotient at zero by continuity and use the
periodicity of $D_b(n)$ modulo $p$. Thus $f_b$ is admissible, with
\begin{equation}\label{eq:interpolant-integral}
 \int_{\T}f_b=\frac1p\sum_{j=0}^{p-1}b_j.
\end{equation}
The feasible set is closed and bounded, since the $2\times2$ principal
minors give $|b_j|\le b_0=1$. The finite maximum is therefore attained,
and interpolation of a maximizing kernel yields
$\Acal(q/p)=\Lambda_{p,q}/p$.

For any finite vertex-transitive graph $G$, Lov\'asz's product formula
\cite[Theorem~8]{Lovasz79} gives
$\vartheta(G)\vartheta(\overline G)=|V(G)|$.
Since $E_{p/q}$ and $K_{p/q}$ are complementary vertex-transitive graphs,
we obtain \eqref{eq:bridge} in the form
\[
 \Acal(q/p)=\frac{\vartheta(K_{p/q})}{p}
 =\frac1{\vartheta(E_{p/q})}.
\]

By \eqref{eq:hat}, every optimal kernel gives an extremal function.
Conversely, if $f$ is an extremal Tur\'an function, then
\[
 \Acal(q/p)\le\frac1p\sum_jf(j/p)
 \le\frac{\Lambda_{p,q}}p=\Acal(q/p).
\]
Thus the sampled kernel is optimal, and equality in
\eqref{eq:sampling-average} also gives
\begin{equation}\label{eq:alias-zeros}
 \widehat f(\ell p)=0\qquad(\ell\in\Z\setminus\{0\}).
\end{equation}

By Ivanov's theorem \cite{Ivanov06,II10}, $\Acal$ is continuous.
The triangular function $(1-\distT{x}/h)_+$ has integral $h$ and
nonnegative Fourier coefficients by the calculation in
\eqref{eq:hat-fourier}. Since $\Acal(h)\ge h>0$, the function
$1/\Acal(1/r)$ is continuous for $r>2$ and agrees with $F$ at every
rational parameter by \eqref{eq:bridge}. By density,
\eqref{eq:elementary} extends to $2\le F(r)\le r$ for all real $r>2$,
whence $F(r)\to2$ as $r\downarrow2$. The extension is unique because
the rationals are dense.
\end{proof}

In particular, if $r>2$ is irrational, then
\[
 F(r)=\lim_{n\to\infty}\vartheta(E_{p_n/q_n})
 \quad\text{for every rational sequence }p_n/q_n\to r.
\]
By density, the extension is also nondecreasing.

Sampling the interpolant $f_b$ recovers $b$. For the description of
all continuous extremizers at rational support widths, see
\cite[Section~10]{II10}. The following identity separates the loss in
the finite problem from the Fourier mass at nonzero multiples of $p$.

\begin{proposition}[A deficit identity]\label{prop:deficit}
For $p>2q\ge2$ and any function $f$ admissible for $\Acal(q/p)$,
the samples $b_j=f(j/p)$ satisfy
\begin{equation}\label{eq:deficit}
 \Acal(q/p)-\int_{\T}f
 =\frac{\Lambda_{p,q}-\sum_{j=0}^{p-1}b_j}{p}
   +\sum_{\ell\in\Z\setminus\{0\}}\widehat f(\ell p).
\end{equation}
Both terms on the right are nonnegative.
\end{proposition}
\begin{proof}
Adding and subtracting $p^{-1}\sum_jb_j$ splits the deficit into two
terms. We evaluate the first using \eqref{eq:bridge} and \eqref{eq:Lambda}
and the second using \eqref{eq:sampling-average}. Both are nonnegative
since $b$ is feasible and $\widehat f$ is nonnegative.
\end{proof}

For later use, the corresponding cyclic program for $E_{p/q}$ is
\begin{equation}\label{eq:cyclic-lp}
 F(p/q)=\max\left\{\sum_{j\in\Z_p}b_j:
 \begin{array}{l}
 b_0=1,\quad b_j=b_{-j},\quad b_j=0\ (0<|j|_p<q),\\
 D_b(k)\ge0\quad(k\in\Z_p)
 \end{array}\right\}.
\end{equation}
The two programs reflect the complementary edge sets. In
\eqref{eq:Lambda}, the kernel vanishes outside the short interval,
whereas the kernel in \eqref{eq:cyclic-lp} vanishes inside the
punctured interval.

\section{Finite extremal formulas and Farey approximations}\label{sec:finite}
For coprime integers $M\ge2N$ with $N\ge2$, the formula of
Bachoc, P\^echer and Thi\'ery \cite[Theorem~1.2]{BPT13} reads
\begin{equation}\label{eq:BPT}
 \begin{split}
 Q_{M,N}(x)&=\prod_{j=1}^{N-1}
 \frac{\cos x-\cos(2\pi\lfloor jM/N\rfloor/M)}
      {1-\cos(2\pi\lfloor jM/N\rfloor/M)},\\
 F(M/N)&=M[Q_{M,N}]_0,
 \end{split}
\end{equation}
where $[Q]_0$ is the constant Fourier coefficient of $Q$.
Since $Q_{M,N}$ has trigonometric degree $N-1$, we have
\[
 [Q_{M,N}]_0=\frac1N\sum_{\ell=0}^{N-1}Q_{M,N}(2\pi\ell/N).
\]

To use \eqref{eq:BPT} along Farey neighbors, we first permute the
interpolation nodes. We then express the constant coefficient in terms
of successive differences of Fourier coefficients. Related nodes and
sine products occur in the discrete Fej\'er problem
\cite[Section~1, equations~(1.42)--(1.45)]{IGR05}. See also
\cite[Section~8]{II10} and \cite[Section~3.3]{BPT13}.

\begin{lemma}[Permutation of interpolation nodes]\label{lem:roots}
If $cN\equiv1\pmod M$, then the nodes in \eqref{eq:BPT}, counted with
multiplicity, are
\[
 \left\{\cos(2\pi cj/M):1\le j<N\right\}.
\]
\end{lemma}
\begin{proof}
For $1\le j<N$, write $jM=N\lfloor jM/N\rfloor+r_j$.
Since $M$ and $N$ are coprime, the remainders $r_j$ run through
$1,\ldots,N-1$. Modulo $M$, we have $\lfloor jM/N\rfloor\equiv-cr_j$,
so the evenness and periodicity of the cosine give the stated nodes
with their multiplicities.
\end{proof}

\begin{lemma}[Coefficient differences]\label{lem:recurrence}
Let $N\ge2$ be an integer and suppose that
\[
 P(x)=\prod_{j=1}^{N-1}\frac{\cos x-\cos(2jt)}{1-\cos(2jt)},
 \qquad (N+\eta)t\in\pi\Z,
\]
and all denominators are nonzero. If the numbers
\[
 u_1=1,\qquad
 u_k=\prod_{j=1}^{k-1}\frac{\sin((j+\eta)t)}{\sin((j-\eta)t)},\quad 2\le k\le N,
\]
are well-defined and positive, then
\begin{equation}\label{eq:c0}
 [P]_0=\frac{\sum_{k=1}^N u_k}{\sum_{k=1}^N(2k-1)u_k}.
\end{equation}
\end{lemma}
\begin{proof}
Factoring each cosine difference into a product of two sines yields
\begin{align}
 &\sin(x/2+t)\sin(x/2+(1+\eta)t)P(x+2t)\notag\\
 &\hspace{22mm}=\sin(x/2)\sin(x/2-\eta t)P(x).\label{eq:shift}
\end{align}
Indeed, cancellation in the two products first gives
\[
 \frac{P(x+2t)}{P(x)}=
 \frac{\sin(x/2+Nt)\sin(x/2)}
 {\sin(x/2+t)\sin(x/2-(N-1)t)}.
\]
The relation $(N+\eta)t\in\pi\Z$ gives \eqref{eq:shift} wherever the
quotient is defined, and continuity extends the identity to every $x$.

Writing $P(x)=\sum_{j=-(N-1)}^{N-1}c_je^{ijx}$, with $c_{-j}=c_j$ and
$c_N=0$, we compare coefficients in \eqref{eq:shift} to obtain
\[
 \sin((j-\eta)t)(c_{j+1}-c_j)
 =\sin((j+\eta)t)(c_j-c_{j-1}),\quad 1\le j<N.
\]
With $d_1=c_0-c_1$, the recurrence gives $c_{k-1}-c_k=d_1u_k$,
whence $c_j=d_1\sum_{k=j+1}^N u_k$ for $0\le j<N$ by summation. Since $P(0)=1$,
\[
 1=c_0+2\sum_{j=1}^{N-1}c_j
   =d_1\sum_{k=1}^N(2k-1)u_k.
\]
Substituting the resulting value of $d_1$ into the formula for $c_0$
yields \eqref{eq:c0}.
\end{proof}

For the rest of this section, we fix coprime integers $p>2q$ and
denote the inverse of $q$ modulo $p$ by $a\in\{1,\ldots,p-1\}$.
We define
\begin{equation}\label{eq:rho}
 \rho_0=1,\qquad
 \rho_j=\prod_{h=1}^{j}
 \frac{\sin\bigl(\pi(ha-1)/p\bigr)}
      {\sin\bigl(\pi(ha+1)/p\bigr)},\quad 1\le j<q,
\end{equation}
and set
\begin{equation}\label{eq:UV}
 U_{p,q}=\sum_{j=0}^{q-1}\rho_j,\qquad
 V_{p,q}=\sum_{j=0}^{q-1}(2j+1)\rho_j.
\end{equation}
For $1\le h<q$, the residue of $ha$ modulo $p$ cannot be $0$ or
$\pm1$. Otherwise, multiplication by $q$ would give $h\equiv0$ or
$\pm q\pmod p$, contrary to $1\le h<q<p/2$. The two sines in each
factor of \eqref{eq:rho} therefore have the same nonzero sign, whence
$U_{p,q},V_{p,q}>0$. For $q=1$, both sums equal one.

\begin{proposition}\label{prop:central}
For coprime integers $p>2q$, we have
\begin{equation}\label{eq:central}
 F(p/q)=p\frac{U_{p,q}}{V_{p,q}}.
\end{equation}
\end{proposition}
\begin{proof}
The case $q=1$ follows from $F(p)=p$. For $q\ge2$, we apply
Lemma~\ref{lem:roots} with $(M,N,c)=(p,q,a)$ and set
\[
 t=\frac{\pi a}{p},\qquad \eta=-\frac1a,
 \qquad b=\frac{qa-1}{p}\in\Z.
\]
Since $(q+\eta)t=b\pi$, the weights in Lemma~\ref{lem:recurrence}
are $u_k=\rho_{k-1}$, which are positive by the preceding argument.
Substitution into \eqref{eq:BPT} and \eqref{eq:c0} yields \eqref{eq:central}.
\end{proof}

\begin{lemma}[A nonnegative optimal kernel]\label{lem:positive-optimum}
For every representation $r=p/q>2$, the program \eqref{eq:cyclic-lp}
admits an optimal kernel with nonnegative entries. In particular,
there is a nonnegative even measure
$\mu_0=\delta_0+\sigma$ on $\T$ such that
\begin{equation}\label{eq:kernel-mass}
 \widehat\mu_0(n)\ge0\quad(n\in\Z),\qquad
 \supp\sigma\subseteq\{x:\distT{x}\ge1/r\},\qquad
 \sigma(\T)=F(r)-1.
\end{equation}
\end{lemma}
\begin{proof}
Suppose first that $p,q$ are coprime and $q\ge2$, and let $Q=Q_{p,q}$
be the polynomial in \eqref{eq:BPT}. By the proof of
Lemma~\ref{lem:recurrence}, $d_1>0$ and
$c_j=d_1\sum_{k=j+1}^q\rho_{k-1}>0$ for $0\le j<q$, so all Fourier
coefficients of $Q$ are nonnegative.

We also have $Q(2\pi k/p)\ge0$ for every integer $k$.
The roots indexed by $j$ and $q-j$ are the cosines of two consecutive grid
angles, because
\[
 \left\lfloor\frac{(q-j)p}{q}\right\rfloor
 =p-1-\left\lfloor\frac{jp}{q}\right\rfloor.
\]
No grid cosine lies strictly between these two roots, so the product of
their factors is nonnegative on the grid. If $q$ is even, the unpaired
root also gives a nonnegative factor since it is the smallest grid cosine.
All the normalizing denominators in \eqref{eq:BPT} are positive.

Let $b_k=Q(2\pi ak/p)$, where $a$ is the inverse of $q$ modulo $p$.
The grid calculation gives $b_k\ge0$, and the kernel is positive
definite since $D_b(\ell)=p\sum_{aj+\ell\equiv0\pmod p}c_j\ge0$.
We have $b_0=1$, while Lemma~\ref{lem:roots} gives $b_k=0$ for
$0<|k|_p<q$. Summing the Fourier series on the grid yields
$\sum_kb_k=p[Q]_0=F(p/q)$, so $b$ is optimal.
For $q=1$, the constant kernel $b_k=1$ is optimal.

For an arbitrary representation $r=p/q$, write $p=dp_0$ and $q=dq_0$,
where $p_0,q_0$ are coprime. With $b^0$ denoting the kernel just
constructed on $\Z_{p_0}$, we define a kernel on $\Z_p$ by
\[
 b_k=
 \begin{cases}
 b^0_{k/d},&d\mid k,\\
 0,&d\nmid k.
 \end{cases}
\]
Its Fourier transform at $\ell$ is nonnegative since it equals the
Fourier transform of $b^0$ at $\ell\bmod p_0$. The construction
preserves the required zero entries and the normalization $b_0=1$.
Since $\sum_kb_k=F(p_0/q_0)=F(p/q)$, the kernel remains optimal and
the associated measure $\mu_0=\sum_{k\in\Z_p}b_k\delta_{k/p}$ satisfies
\eqref{eq:kernel-mass}.
\end{proof}

\subsection{Approximation of a fixed rational parameter}

Fix a reduced rational number $p/q>2$. As before, let $a$ be the inverse
of $q$ modulo $p$, and put $b=(qa-1)/p$. For a fixed sign
$s\in\{1,-1\}$ and integers $n\ge2$, we define
\begin{equation}\label{eq:farey}
 M_n=pn+sa,\quad N_n=qn+sb,\quad
 \eta=s/p,\quad L=n+sa/p,\quad t=\pi/L.
\end{equation}
These numbers satisfy
\begin{equation}\label{eq:determinant}
 qM_n-pN_n=s,\qquad M_n=pL,\qquad qL=N_n+\eta,
\end{equation}
and
\begin{equation}\label{eq:delta}
 \frac{M_n}{N_n}=\frac pq+s\delta_n,
 \qquad \delta_n=\frac1{qN_n},\qquad L\delta_n\longrightarrow\frac1{q^2}.
\end{equation}
The determinant identity in \eqref{eq:determinant} implies that
$M_n,N_n$ are coprime and that $-sp$ is the inverse of $N_n$ modulo
$M_n$. Since $M_n>2N_n$, we can apply Lemma~\ref{lem:roots} to write
the polynomial in \eqref{eq:BPT} as
\[
 P_n(x)=\prod_{j=1}^{N_n-1}
 \frac{\cos x-\cos(2jt)}{1-\cos(2jt)}.
\]
Since $(N_n+\eta)t=q\pi$, Lemma~\ref{lem:recurrence} applies with
\begin{equation}\label{eq:weights}
 u_1=1,\qquad u_k=\prod_{j=1}^{k-1}
 \frac{\sin((j+\eta)\pi/L)}{\sin((j-\eta)\pi/L)},\quad 2\le k\le N_n.
\end{equation}
To verify that these weights are positive, we estimate the distance
from each index $1\le j<N_n$ to the zeros of $\sin(\pi x/L)$.
For $1\le h<q$, the residue bound after \eqref{eq:UV} gives
$\operatorname{dist}(hL,\Z)\ge2/p$. At the endpoints, the corresponding
distances are $j\ge1$ and $qL-j\ge1+\eta>|\eta|$. Thus the interval
$[j-|\eta|,j+|\eta|]$ contains no zero of $\sin(\pi x/L)$, so every
ratio in \eqref{eq:weights} is positive.

Set $y_k=(k-1/2)/L$, and define
\begin{equation}\label{eq:moments}
 S_n=\sum_{k=1}^{N_n}u_k,\qquad
 T_n=\sum_{k=1}^{N_n}2y_ku_k.
\end{equation}
Equations \eqref{eq:BPT} and \eqref{eq:c0} give
\begin{equation}\label{eq:exacttheta}
 F(M_n/N_n)=p\frac{S_n}{T_n}.
\end{equation}
The leading terms of $S_n$ and $T_n$ recover $F(p/q)$, whereas their
constant terms determine the first change in the ratio.

\section{Sharp asymptotics at rational parameters}\label{sec:sharp}
The constants in Theorem~\ref{thm:sharp} are
\begin{equation}\label{eq:K}
 K_{p,q}^{\pm}=
 \frac{q^{\,2\pm4/p}\pi^{1/2\pm2/p}\Gamma(1\pm1/p)^2}
 {2V_{p,q}\Gamma(1\mp1/p)\Gamma(3/2\pm1/p)},
\end{equation}
where $p/q>2$ is reduced and $V_{p,q}$ is defined in \eqref{eq:UV}.
Both constants are positive since $V_{p,q}>0$ and all the arguments
of the Gamma functions are positive.

With the notation of \eqref{eq:farey}--\eqref{eq:weights}, we set
\[
 \gamma=2\eta\in(-1,1),\qquad
 A_\eta=\frac{\Gamma(1-\eta)}{\Gamma(1+\eta)}.
\]
On each interval $(j,j+1)$ with $0\le j<q$, we set $\rho(y)=\rho_j$,
where the weights in \eqref{eq:rho} are the same on both sides of $p/q$.

\begin{lemma}[Expansion of the weighted sum]\label{lem:matching}
For fixed $p,q,s$ and $f\in C^2([0,q])$, we have, as $n\to\infty$,
\begin{align}
 \sum_{k=1}^{N_n}u_kf(y_k)
 ={}&A_\eta\pi^{-\gamma}L^{1+\gamma}
 \sum_{j=0}^{q-1}\rho_j
 \int_j^{j+1}|\sin(\pi y)|^\gamma f(y)\dd y\notag\\
 &+\frac{\eta}{1+2\eta}f(0)+o(1).
 \label{eq:matching}
\end{align}
\end{lemma}
\begin{proof}
The zeros of $\sin(\pi y)$ divide $[0,q]$ into $q$ unit intervals.
Away from these zeros, we use the midpoint rule. Near each zero, we
sum the limiting weights exactly and compare the result with the
integral over the same block. We first let $n\to\infty$ with the block
size fixed and then let the block size tend to infinity.

\Needspace{6\baselineskip}
\smallskip
\noindent\textbf{Step~1.} \emph{Estimates for the weights away from the zeros.}
We separate the zeros of the sine from its smooth factor by setting
\[
 B(y)=\frac{\sin(\pi y)}{\pi y\prod_{h=1}^{q}(h-y)},\qquad \psi(y)=\log B(y).
\]
At $0,1,\ldots,q$, we define $B$ by continuity, obtaining a smooth
positive function on a neighborhood of $[0,q]$. In particular,
\[
 B(0)=\frac1{q!},\qquad \psi'(0)=\mathcal H_q:=\sum_{h=1}^{q}\frac1h.
\]
Factoring each sine in \eqref{eq:weights} gives the exact identity
\begin{align}
 u_k={}&A_\eta\frac{\Gamma(k+\eta)}{\Gamma(k-\eta)}
 \prod_{h=1}^{q}\left[
 \frac{\Gamma(hL-\eta)}{\Gamma(hL+\eta)}
 \frac{\Gamma(hL-k+1+\eta)}{\Gamma(hL-k+1-\eta)}
 \right]e^{H_k},\label{eq:gamma}\\
 H_k={}&\sum_{j=1}^{k-1}
 \left[\psi((j+\eta)/L)-\psi((j-\eta)/L)\right].\notag
\end{align}
To check that the Gamma factors have no poles, we first consider $h<q$.
In this case, the residue calculation following \eqref{eq:rho} shows
that $hL\pm\eta$ is not an integer.
For $h=q$, the last two arguments are $N_n-k+1+2\eta$ and $N_n-k+1$,
which are positive. The arguments $k\pm\eta$ and $hL\pm\eta$ are also
positive.

Taylor expansion and the trapezoidal rule give
\begin{align*}
 H_k
 &=\frac{2\eta}{L}\sum_{j=1}^{k-1}\psi'(j/L)+O_{p,q}(L^{-2})\\
 &=2\eta\bigl(\psi(k/L)-\psi(0)\bigr)
   -\frac{\eta}{L}\bigl(\psi'(0)+\psi'(k/L)\bigr)
   +O_{p,q}(L^{-2}).
\end{align*}
The errors are uniform for $1\le k\le N_n$ since the sum has $O(L)$
terms and the derivatives of $\psi$ through order three are bounded
on a fixed neighborhood of $[0,q]$. Expanding once more about
$y_k=(k-1/2)/L$, we obtain
\begin{equation}\label{eq:H}
 H_k=2\eta\log\frac{B(y_k)}{B(0)}-\frac{\eta \mathcal H_q}{L}+O_{p,q}(L^{-2}).
\end{equation}
The factors in \eqref{eq:gamma} that do not depend on $k$ satisfy
\[
 \prod_{h=1}^{q}\frac{\Gamma(hL-\eta)}{\Gamma(hL+\eta)}
 =L^{-q\gamma}(q!)^{-\gamma}
 \exp\left(\frac{\eta \mathcal H_q}{L}+O_{p,q}(L^{-2})\right).
\]
Thus the terms of order $L^{-1}$ cancel.

For the remaining factors, we use the centered expansion
\begin{equation}\label{eq:centered}
 \frac{\Gamma(z+1/2+\eta)}{\Gamma(z+1/2-\eta)}
 =z^{2\eta}\bigl(1+O_\eta(z^{-2})\bigr)
 \qquad(z\to+\infty).
\end{equation}
When a Gamma argument is negative, we first apply the reflection
formula. Each crossing of $hL$ introduces the factor
\begin{equation}\label{eq:reflection}
 R_h=\frac{\sin(\pi(hL-\eta))}{\sin(\pi(hL+\eta))}
 =\frac{\sin(\pi(ha-1)/p)}{\sin(\pi(ha+1)/p)}.
\end{equation}
Since $hL=hn+hsa/p$ and $\eta=s/p$, the signs cancel in the quotient
for either choice of $s$, giving $\prod_{h=1}^{j}R_h=\rho_j$.
Away from fixed index neighborhoods of $0,L,\ldots,qL$, we obtain
\begin{equation}\label{eq:bulk}
 u_k=A_\eta(L/\pi)^\gamma\rho(y_k)|\sin(\pi y_k)|^\gamma
 \left[1+O_{p,q}\left(L^{-2}+
 \sum_{h=0}^{q}|hL-k+1/2|^{-2}\right)\right].
\end{equation}
Here, the powers in \eqref{eq:gamma} combine by the identity
$y\prod_h|h-y|B(y)=|\sin(\pi y)|/\pi$.

\Needspace{6\baselineskip}
\smallskip
\noindent\textbf{Step~2.} \emph{The midpoint rule away from the zeros.}
Fix a large integer $J$. We exclude the first and last $J$ indices
and, for each $1\le h<q$, the block of indices
$k=\lfloor hL\rfloor+1+j$ with $-J\le j\le J$.
For sufficiently large $n$, these blocks are disjoint. Let
$\mathcal I_{n,J}$ denote the remaining index set and put
\[
 \Omega_{n,J}=\bigcup_{k\in\mathcal I_{n,J}}
 \left[\frac{k-1}{L},\frac{k}{L}\right].
\]
These intervals lie in $[0,q]$ and avoid all the zeros of the sine.
Equation \eqref{eq:bulk} and the midpoint rule give
\begin{equation}\label{eq:error}
 \begin{split}
 \biggl|\sum_{k\in\mathcal I_{n,J}}u_kf(y_k)
 &-A_\eta\pi^{-\gamma}L^{1+\gamma}
 \int_{\Omega_{n,J}}\rho(y)|\sin(\pi y)|^\gamma f(y)\dd y\biggr|\\
 &\le C_{p,q,f}\bigl(J^{\gamma-1}+L^{\gamma-1}\bigr).
 \end{split}
\end{equation}
The constant is independent of $J$ and $n$ once $J$ is large and
$n$ is sufficiently large relative to $J$. To see this, let
$d=\min_{0\le h\le q,\,h\in\Z}|k-1/2-hL|$.
Near a zero, $L^\gamma|\sin(\pi y_k)|^\gamma=O(d^\gamma)$, so
\eqref{eq:bulk} contributes an error of $O(d^{\gamma-2})$ per cell.
The midpoint rule gives the same error after scaling, since the
second derivative of $\rho(y)|\sin(\pi y)|^\gamma f(y)$ is
$O(|y-h|^{\gamma-2})$ near $h$. Each unit range of distances contains
at most $2(q+1)$ cell centers, so we can sum both errors using
\[
 \sum_{m\ge J-1}m^{\gamma-2}\le C_\gamma J^{\gamma-1}.
\]
On intervals a fixed distance from the zeros, the total error is
$O(L^{\gamma-1})$. It remains to compare each excluded sum with the
integral over its block.

\Needspace{6\baselineskip}
\smallskip
\noindent\textbf{Step~3.} \emph{The constant term at the left endpoint.}
For each fixed $k$, equation \eqref{eq:gamma} gives
\[
 u_k\longrightarrow A_\eta\frac{\Gamma(k+\eta)}{\Gamma(k-\eta)}.
\]
To sum these limits, we introduce $G(x)=\Gamma(x+1+a)/\Gamma(x+b)$
for $a-b=\gamma$. The Gamma recurrence yields the telescoping identity
\[
 G(x)-G(x-1)=(1+\gamma)\frac{\Gamma(x+a)}{\Gamma(x+b)}
\]
wherever the ratios are defined, with $1/\Gamma(0)=0$.
Taking $a=\eta$ and $b=-\eta$ and applying Stirling's formula gives
\begin{align}
 A_\eta\sum_{k=1}^{J}\frac{\Gamma(k+\eta)}{\Gamma(k-\eta)}
 &=\frac{A_\eta}{1+\gamma}
   \frac{\Gamma(J+1+\eta)}{\Gamma(J-\eta)}
   +\frac{\eta}{1+\gamma}\notag\\
 &=\frac{A_\eta}{1+\gamma}J^{1+\gamma}
   +\frac{\eta}{1+\gamma}+O_\eta(J^{\gamma-1}).\label{eq:left}
\end{align}
For fixed $J$, the scaled integral over $[0,J/L]$ tends to
$A_\eta J^{1+\gamma}f(0)/(1+\gamma)$, so the limiting difference
between the block sum and the scaled integral is
\[
 \frac{\eta}{1+\gamma}f(0)+O_{p,q,f}(J^{\gamma-1}).
\]

\Needspace{6\baselineskip}
\smallskip
\noindent\textbf{Step~4.} \emph{Cancellation at the interior zeros.}
For a fixed integer $1\le h<q$, let
\[
 \beta_h=\{hsa/p\}=\{hL\},\qquad
 \alpha_h=\beta_h+\eta,\quad \zeta_h=\beta_h-\eta,
\]
where $\{x\}$ denotes the fractional part of $x$.
The residue bound gives $|\eta|<\beta_h<1-|\eta|$, so that
$0<\alpha_h,\zeta_h<1$.
For $k=\lfloor hL\rfloor+1+j$, the $h$th local ratio in
\eqref{eq:gamma} is $\Gamma(\alpha_h-j)/\Gamma(\zeta_h-j)$.
We apply \eqref{eq:centered} to the other local ratios, first reflecting
those associated with zeros to the left of $h$. The reflection factors
give $\rho_{h-1}$, and the smooth factors cancel because
\[
 hB(h)\prod_{\substack{1\le m\le q\\m\ne h}}|m-h|
 =\lim_{y\to h}\frac{|\sin(\pi y)|}{\pi|y-h|}=1.
\]
For each fixed $j$, we therefore have
\begin{equation}\label{eq:internalprofile}
 u_{\lfloor hL\rfloor+1+j}\longrightarrow
 A_\eta\rho_{h-1}\frac{\Gamma(\beta_h+\eta-j)}
 {\Gamma(\beta_h-\eta-j)}.
\end{equation}
The cell center is $y_k=h+(j+1/2-\beta_h)/L$. Applying the telescoping
identity from Step~3 to the entire block, we obtain
\begin{align}
 \sum_{j=-J}^{J}\frac{\Gamma(\alpha_h-j)}{\Gamma(\zeta_h-j)}
 =\frac1{1+\gamma}\left[
 \frac{\Gamma(\alpha_h+J+1)}{\Gamma(\zeta_h+J)}
 -\frac{\Gamma(\alpha_h-J)}{\Gamma(\zeta_h-J-1)}
 \right].\label{eq:internalexact}
\end{align}
Reflecting the second ratio introduces the factor
$-\sin(\pi\zeta_h)/\sin(\pi\alpha_h)=-R_h$, so the two leading terms
add. By Stirling's formula, the sum in
\eqref{eq:internalexact} equals
\begin{equation}\label{eq:internalmatch}
 \frac{(J+\beta_h)^{1+\gamma}
       +R_h(J+1-\beta_h)^{1+\gamma}}{1+\gamma}
       +O_{p,q}(J^{\gamma-1}).
\end{equation}

The cells in the block extend from $h-(J+\beta_h)/L$ to
$h+(J+1-\beta_h)/L$. On the two sides of $h$, the weights are
$\rho_{h-1}$ and $\rho_h=R_h\rho_{h-1}$. The scaled integral over
the block therefore tends to
\[
 A_\eta\rho_{h-1} f(h)
 \frac{(J+\beta_h)^{1+\gamma}+R_h(J+1-\beta_h)^{1+\gamma}}{1+\gamma}.
\]
By \eqref{eq:internalmatch}, the limiting difference is
$O_{p,q,f}(J^{\gamma-1})$, so no interior zero contributes a constant.

\Needspace{6\baselineskip}
\smallskip
\noindent\textbf{Step~5.} \emph{Cancellation at the right endpoint.}
For each fixed $j\ge0$, the relation $qL=N_n+\eta$ gives
\[
 u_{N_n-j}\longrightarrow
 A_\eta\rho_{q-1}\frac{\Gamma(j+1+\gamma)}{\Gamma(j+1)},\qquad
 y_{N_n-j}=q-\frac{j+\eta+1/2}{L}.
\]
For the last $J$ terms, the telescoping identity from Step~3 and
Stirling's formula yield
\begin{align}
 \sum_{j=0}^{J-1}\frac{\Gamma(j+1+\gamma)}{\Gamma(j+1)}
 &=\frac{\Gamma(J+1+\gamma)}{(1+\gamma)\Gamma(J)}\notag\\
 &=\frac{(J+\eta)^{1+\gamma}}{1+\gamma}
   +O_\eta(J^{\gamma-1}).\label{eq:right}
\end{align}
Multiplication by $A_\eta\rho_{q-1}f(q)$ gives the limit of the
weighted sum over this block. For either sign of $\eta$, the
corresponding integral runs from
$q-(J+\eta)/L$ to $q$. Its scaled limit equals the leading term in
\eqref{eq:right} multiplied by $A_\eta\rho_{q-1}f(q)$, so the right
endpoint contributes no constant term. When $\eta<0$, the last full cell
extends past $q$, which is why we stop the integral at $q$.

\Needspace{6\baselineskip}
\smallskip
\noindent\textbf{Step~6.} \emph{The remainder.}
With $J$ fixed, we let $n\to\infty$. In each excluded block, replacing
$f$ by its value at the corresponding zero produces an error tending
to zero in both the sum and the integral. We write the full remainder as
\begin{align*}
 R_n(f)={}&\sum_{k=1}^{N_n}u_kf(y_k)
 -A_\eta\pi^{-\gamma}L^{1+\gamma}
 \int_0^q\rho(y)|\sin(\pi y)|^\gamma f(y)\dd y\\
 &-\frac{\eta}{1+\gamma}f(0).
\end{align*}
Combining the midpoint estimate \eqref{eq:error} with the three block
estimates \eqref{eq:left}, \eqref{eq:internalmatch} and \eqref{eq:right},
we obtain
\[
 \limsup_{n\to\infty}|R_n(f)|\le C_{p,q,f}J^{\gamma-1}.
\]
Since $\gamma<1$, letting $J\to\infty$ yields \eqref{eq:matching}.
For $q=1$, there are no interior zeros, so only the two endpoint
calculations are needed in addition to the midpoint estimate.
\end{proof}

\begin{proof}[Proof of Theorem~\ref{thm:sharp}]
By periodicity, it suffices to integrate the sine factor over $[0,1]$.
The beta integral gives
\[
 I_\eta=\int_0^1\sin^{2\eta}(\pi y)\dd y
 =\frac{\Gamma(1/2+\eta)}{\sqrt\pi\Gamma(1+\eta)}.
\]
The common coefficient in the leading terms of the two weighted sums is
\begin{equation}\label{eq:C}
 C_\eta=A_\eta\pi^{-2\eta}I_\eta
 =\frac{\Gamma(1-\eta)\Gamma(1/2+\eta)}
 {\pi^{2\eta+1/2}\Gamma(1+\eta)^2}.
\end{equation}
Applying Lemma~\ref{lem:matching} to $f=1$ and $f(y)=2y$ and using
the symmetry of the sine power about the midpoint of each interval
$(j,j+1)$, we obtain
\begin{align}
 S_n&=C_\eta U_{p,q}L^{1+2\eta}
       +\frac{\eta}{1+2\eta}+o(1),\label{eq:S}\\
 T_n&=C_\eta V_{p,q}L^{1+2\eta}+o(1).\label{eq:T}
\end{align}
The constant correction in \eqref{eq:T} is zero because $f(0)=0$.
Using \eqref{eq:central} and \eqref{eq:exacttheta}, we obtain
\begin{align}
 F(M_n/N_n)
 &=p\frac{S_n}{T_n}\notag\\
 &=F(p/q)+\frac{p\eta}{(1+2\eta)C_\eta V_{p,q}}
      L^{-(1+2\eta)}+o(L^{-(1+2\eta)}).\label{eq:localresult}
\end{align}
Since $p\eta=s$ and $L\delta_n\to q^{-2}$, the positive leading constant
on side $s$ is
\[
 \frac{q^{2(1+2\eta)}}{(1+2\eta)C_\eta V_{p,q}},\qquad \eta=s/p.
\]
The identity
$(1+2\eta)\Gamma(1/2+\eta)=2\Gamma(3/2+\eta)$ gives \eqref{eq:K}.

To pass from the two sequences to arbitrary real increments, we use
the fact that $\delta_n=1/(q(qn+sb))$ decreases to zero on each side
with $\delta_n/\delta_{n+1}\to1$. Both functions
\[
 F(p/q+\delta)-F(p/q),\qquad F(p/q)-F(p/q-\delta)
\]
are nondecreasing in $\delta$.
For each sufficiently small $\delta>0$, we choose $n$ with
$\delta_{n+1}\le\delta\le\delta_n$, so that the corresponding increment
lies between its values at these two sequence points.
After division by $\delta^{1+2s/p}$, the two bounds tend to the same
positive constant since $\delta_n/\delta_{n+1}\to1$. This yields
\eqref{eq:mainplus} and \eqref{eq:mainminus} for arbitrary approaches
to $p/q$.
\end{proof}

\section{Optimal uniform H\"older regularity}\label{sec:holder}
The proof of Theorem~\ref{thm:uniform} depends on how close $r$ is to $2$.
Away from $2$, we use the order of $1/r$ in $\T$ to construct translations
that preserve positive definiteness. As $r\downarrow2$, the two endpoints
of the support gap approach the same point on the circle. In this range,
we use the quadratic estimate below to control the cost of truncating
the translations.

\subsection{The endpoint and a sampling inequality}

\begin{proposition}\label{prop:endpoint}
As $\delta\downarrow0$,
\begin{equation}\label{eq:endpoint}
 F(2+\delta)=2+\frac{\pi^2}{8}\delta^2+O(\delta^3).
\end{equation}
Moreover, for every $x\ge0$,
\begin{equation}\label{eq:endpoint-bound}
 0\le F(2+x)-2\le\frac{4\pi^2}{9}x^2.
\end{equation}
\end{proposition}
\begin{proof}
The complement of $E_{(2q+1)/q}$ is a cycle since its edges have
differences $\pm q$ and $q$ is coprime to $2q+1$. The odd-cycle formula and the identity for vertex-transitive
graphs \cite{Lovasz79,BPT13} give
\[
 F(2+1/q)=1+\sec\frac{\pi}{2q+1}.
\]
For $\chi(t)=1+\sec(\pi t/(2+t))$, we have
$\chi(t)=2+\pi^2t^2/8+O(t^3)$ and $\chi'(t)=O(t)$ as $t\downarrow0$.
For $1/(q+1)\le\delta\le1/q$, monotonicity gives
\[
 \chi(1/(q+1))\le F(2+\delta)\le\chi(1/q).
\]
Since $1/q$ and $1/(q+1)$ both differ from $\delta$ by $O(\delta^2)$,
the derivative bound places both endpoints within $O(\delta^3)$ of
$\chi(\delta)$, yielding \eqref{eq:endpoint}.

For $0<x\le1$, we prove \eqref{eq:endpoint-bound} by choosing
$q=\lfloor1/x\rfloor\ge1$ and using monotonicity with $x\le1/q$ to get
\[
 F(2+x)-2\le\sec\frac{\pi}{2q+1}-1
 \le\left(\frac{\pi}{2q+1}\right)^2.
\]
The last inequality uses the bounds $1-\cos u\le u^2/2$ and
$\cos u\ge1/2$ on $0\le u\le\pi/3$. Moreover,
\[
 \frac1{2q+1}\le\frac{q+1}{2q+1}x\le\frac23x,
\]
which gives the required bound. For $x\ge1$, we have
$F(2+x)-2\le x\le x^2$ by \eqref{eq:elementary}, while the case
$x=0$ follows from $F(2)=2$.
\end{proof}

The following sampling inequality applies to signed measures with
nonnegative Fourier coefficients. We will need this generality when
the translation weights depend on position.

\begin{lemma}[Exact triangular sampling]\label{lem:sampling}
Let $N\ge2$ and $1\le Q\le N/2$ be integers. Suppose
$\mu=B\delta_0+\sigma$ is a finite real even signed measure with $\widehat\mu(n)\ge0$ for every $n\in\Z$,
$B>0$, and $\supp\sigma\subseteq\{x:\distT{x}\ge Q/N\}$. Then
\begin{equation}\label{eq:sampling}
 F(N/Q)\ge\frac{\mu(\T)}B.
\end{equation}
\end{lemma}
\begin{proof}
The periodic triangular function $h_N(x)=(1-N\distT{x})_+$ satisfies
\[
 \widehat h_N(n)=\frac1N\left(\frac{\sin(\pi n/N)}{\pi n/N}\right)^2\ge0,
 \qquad h_N(j/N)=\mathbf1_{\{j=0\}},
\]
and
\[
 \sum_{j=0}^{N-1}h_N(j/N-x)=1.
\]
The convolution $g=h_N*\mu$ is continuous and positive definite,
and the support condition on $\sigma$ ensures that $g(0)=B$.
If $0<|j|_N<Q$ and $y\in\supp\sigma$, then
\[
 \distT{y-j/N}\ge\frac{Q-|j|_N}{N}\ge\frac1N,
\]
so $g(j/N)=0$. The kernel $b_j=g(j/N)/B$ is therefore feasible in
\eqref{eq:cyclic-lp}, and the identity $\sum_jh_N(j/N-x)=1$ gives
$\sum_jb_j=\mu(\T)/B$, as required.
\end{proof}

\subsection{A curve in the complex plane}
We first construct a probability distribution on the positive integers
whose Fourier transform prescribes the translation weights at the right
endpoint of the gap. A geometric bound on its range will allow us to
extend these weights to the whole circle.

Write $e(x)=\exp(2\pi i x)$. For $0<a<1$, let
\[
 P_a(w)=1-(1-w)^a=\sum_{m\ge1}p_m w^m,\qquad
 p_m=(-1)^{m+1}\binom am ,
\]
using the principal branch. The coefficients are positive, and for
$N\ge1$, the binomial identity gives
\begin{equation}\label{eq:tail}
 1-\sum_{m=1}^{N}p_m
 =\prod_{j=1}^{N}(1-a/j)
 \le (1-a)\exp\left(-a\sum_{j=2}^N1/j\right)
 \le \mathrm e(1-a)(N+1)^{-a}.
\end{equation}
Thus $\sum_{m\ge1}p_m=1$ and the series converges absolutely
on the closed unit disk. Put $G_a(u)=P_a(e(u))$ for $u\in\T$.

\begin{lemma}\label{lem:curve}
For $A=\pi a/2$ and $c=\sin A$, the curve $G_a$ lies in
\[
 K_c=\operatorname{conv}\bigl(\{1\}\cup\{z\in\mathbb C:|z|\le c\}\bigr).
\]
The curve meets the boundary of $K_c$ only at the point $G_a(0)=1$.
For $u\ne0$, we have
\begin{equation}\label{eq:wedge}
 |\Im G_a(u)|<(1-\Re G_a(u))\tan A.
\end{equation}
\end{lemma}
\begin{proof}
Since $G_a(0)=1$, it remains to consider $u\ne0$.
After conjugating if necessary, we can express the difference
$1-e(u)$ in the form $2\cos v\,e^{iv}$ with $0\le v<\pi/2$. Writing $D=(2\cos v)^a$
and $z=1-De^{iav}$, we obtain \eqref{eq:wedge} since $av<A$.
The tangents from $1$ to the disk touch it at $c^2\pm ic\sqrt{1-c^2}$,
so \eqref{eq:wedge} places $z$ in the interior of $K_c$ whenever
$\Re z\ge c^2$.

As $v$ increases from $0$ to $\pi/2$, $\Re z=1-D\cos(av)$ increases
from $1-2^a$ to $1$. The modulus is also nondecreasing, since
\[
 \frac{d}{dv}|z|^2
 =\frac{2aD}{\cos v}
 \left(\sin((1+a)v)-(2\cos v)^a\sin v\right)\ge0 .
\]
Indeed, concavity of $\log\sin$ on $(0,\pi)$ gives
$\sin((1+a)v)\ge(\sin v)^{1-a}(\sin 2v)^a$ for $0<v<\pi/2$.
At $\Re z=c^2$, \eqref{eq:wedge} gives $|z|<c$, and monotonicity
extends the bound to $\Re z<c^2$.
\end{proof}

\subsection{Convex combinations of characters}

For $t\in\T$, let $\operatorname{ord}(t)$ be the least positive integer
$m$ with $mt=0$ in $\T$, or $\infty$ if $t$ is irrational.
When $t=1/r$ and $r=p/q$ is reduced, $\operatorname{ord}(t)=p$.

\begin{lemma}\label{lem:characters}
Let $P\ge3$ be an integer and set $a=1-2/P$. Suppose that
$J\subset(0,1/2)$ is compact and $\operatorname{ord}(t)\ge P$
for all $t\in J$. There are constants $M,C$ depending only on $J,P$
with the following property. For each $t\in J$, there are nonnegative
continuous real functions $\lambda_j$ on $\T$, $|j|\le M$, such that
\begin{align}
 &\sum_j\lambda_j(u)=1,\qquad
 \sum_j\lambda_j(u)e(jt)=G_a(u),\label{eq:bary}\\
 &\lambda_j(0)=\mathbf1_{\{j=0\}},\qquad
 \lambda_{-j}(u)=\lambda_j(-u).\label{eq:symmetry}
\end{align}
Writing $\lambda_j(u)=\sum_{k\in\Z}d_{j,k}e(ku)$, we have
\begin{equation}\label{eq:fourier-decay}
 |d_{j,k}|\le C(1+|k|)^{-1-a}.
\end{equation}
\end{lemma}

\begin{proof}
Fix $t_0\in J$ and put $\phi=\pi/P$, so that $A=\pi/2-\phi$ and
$c=\cos\phi$ in Lemma~\ref{lem:curve}. We first construct local
representations of $G_a(u)$ with bounds uniform for $t$ near $t_0$.

\Needspace{6\baselineskip}
\smallskip
\noindent\textbf{Step~1.} \emph{A representation near the origin.}
For each $t$ near $t_0$, we can choose an index $j$ from a fixed
finite set so that
\begin{equation}\label{eq:angle}
 e(jt)=e^{i\psi},\qquad 0<\psi_0\le\psi\le2\phi
\end{equation}
with $\psi_0$ independent of $t$. If $\operatorname{ord}(t_0)>P$,
some character has argument strictly between $0$ and $2\phi$ at $t_0$.
For finite order $m>P$, the orbit contains $e(1/m)$, whereas an
orbit of infinite order is dense. In either case, the same character
works throughout a neighborhood of $t_0$.

If $\operatorname{ord}(t_0)=P$, let $1\le j_0<P$ satisfy
$e(j_0t_0)=e^{2i\phi}$. We choose $j=j_0$ for $t\le t_0$
and $j=j_0-P$ for $t>t_0$. Both characters have argument
$2\phi$ at $t_0$, and our choice makes the argument decrease as $t$
moves away from $t_0$ on either side. Thus \eqref{eq:angle} holds
in a sufficiently small neighborhood without any loss in the critical
exponent $1-2/P$.

For sufficiently small $|u|$, we have $\Re G_a(u)\ge\cos\psi_0$.
By \eqref{eq:wedge} and $\cot\phi\le\cot(\psi/2)$, the point $G_a(u)$
lies in the triangle with vertices $1,e^{i\psi},e^{-i\psi}$.
Indeed, if $G_a(u)=x+iy$, its weights at $e^{\pm i\psi}$ are
\[
 \frac12\left(\frac{1-x}{1-\cos\psi}\ \pm\ \frac{y}{\sin\psi}\right),
\]
and the remaining weight is at $1$. The three weights, indexed by
$j,-j,0$, are nonnegative and affine in $(x,y)$ with uniformly
bounded coefficients. At $u=0$, all the weight lies at $1$.

\Needspace{6\baselineskip}
\smallskip
\noindent\textbf{Step~2.} \emph{Local representations away from the origin.}
At $t_0$, the convex hull of finitely many orbit points contains $K_c$.
Indeed, if $t_0$ has finite order $m\ge P$, its orbit forms a regular
$m$-gon of inradius $\cos(\pi/m)\ge c$. In the irrational case, we
choose finitely many orbit points, including $1$, with all successive
angular gaps strictly smaller than $2\phi$. In both cases, the hull
contains the disk of radius $c$ and the point $1$. By
Lemma~\ref{lem:curve}, every $G_a(u_0)$ with $u_0\ne0$ lies in
the interior of this hull.

For each such $u_0$, we choose a small nondegenerate triangle inside
the hull with $G_a(u_0)$ in its interior and express its vertices as
convex combinations of the chosen orbit points. Keeping the coefficients
fixed, we replace $e(jt_0)$ by $e(jt)$. The resulting triangle still
contains $G_a(u)$ in its interior for $t$ close to $t_0$ and $u$ close
to $u_0$. Since its area stays bounded away from zero, the barycentric
coordinates are affine in $(\Re G_a,\Im G_a)$ with uniformly bounded
coefficients. Substituting the convex combinations for the vertices
gives the local weights.

\Needspace{6\baselineskip}
\smallskip
\noindent\textbf{Step~3.} \emph{A global symmetric representation.}
Outside a smaller arc about zero, finitely many neighborhoods from
Step~2 suffice. By shrinking the neighborhood of $t_0$, we may assume
that all the corresponding representations hold there. A smooth
partition of unity in $u$ combines the local weights, using only the
triangle from Step~1 near zero.

After extending the family of weights by zero to a symmetric index
set, we replace each $\lambda_j(u)$ by
$(\lambda_j(u)+\lambda_{-j}(-u))/2$. Since
$G_a(-u)=\overline{G_a(u)}$, this averaging preserves \eqref{eq:bary}
and gives \eqref{eq:symmetry}. A finite cover of $J$ gives uniform
bounds on the indices and on the coefficients of the affine maps.
For each $t$, we use just one member of this cover, since only
derivatives with respect to $u$ are needed.

\Needspace{6\baselineskip}
\smallskip
\noindent\textbf{Step~4.} \emph{Decay of the Fourier coefficients.}
Near zero, the weights are affine in the real and imaginary parts of
$G_a(u)=1-(1-e(u))^a$. Away from zero, they are smooth with uniform
derivative bounds. For $\ell=1,2$, differentiation therefore gives
\[
 |\lambda_j^{(\ell)}(u)|\le C|u|^{a-\ell},
 \qquad 0<|u|\le1/2.
\]
Since $a>0$, the first derivative is integrable near zero, and
continuity there makes each weight absolutely continuous.
For $K=|k|\ge3$, we integrate by parts once and split the resulting
integral at $|u|=1/K$. On the inner arc, the integral of
$|\lambda_j'|$ is $O(K^{-a})$. On the complementary arc, a second
integration by parts produces two more terms. Combining the
estimates, we obtain
\[
 |d_{j,k}|\le
 \frac{C}{K}\int_0^{1/K}v^{a-1}\dd v
 +\frac{C}{K^2}\left(K^{1-a}+\int_{1/K}^{1/2}v^{a-2}\dd v\right)
 \le C' K^{-1-a}.
\]
The first term comes from the inner arc, whereas $K^{1-a}$ bounds
the derivatives at $\pm1/K$. For the finitely many smaller frequencies,
$\|\lambda_j\|_\infty\le1$ suffices. We obtain \eqref{eq:fourier-decay}
for all $k$ and hence absolute convergence of the Fourier series.
\end{proof}

\subsection{Translations with weights depending on position}

\begin{proposition}\label{prop:compact-interval}
Let $J,P,a$ satisfy the hypotheses of Lemma~\ref{lem:characters}.
There exists $C=C(J,P)$ such that for rational $2\le s<r$ with
$t=1/r\in J$,
\[
 0\le F(r)-F(s)\le C(1/s-1/r)^a .
\]
\end{proposition}

\begin{proof}
Write $\varepsilon=1/s-t$ and $\eta=1/2-\max J>0$.
Since $F(r)\le1/\min J$, it suffices to consider $\varepsilon<\eta/2$.
By Lemma~\ref{lem:positive-optimum}, there is a nonnegative even
measure $\mu=\delta_0+\sigma$ of mass $F(r)$ with nonnegative Fourier
coefficients and $\distT{x}\ge t$ on $\supp\sigma$.

To translate $\mu$ while preserving positive definiteness, we use
the functions in Lemma~\ref{lem:characters} at $t$. In terms of
their Fourier coefficients, the translation weights and their
generating function are
\begin{equation}\label{eq:translation-weights}
 b_k(x)=\sum_{|j|\le M}d_{j,k}e(jx),\qquad
 \sum_{k\in\Z} b_k(x)e(ku)=\sum_{|j|\le M}\lambda_j(u)e(jx).
\end{equation}
Since $d_{-j,k}=d_{j,-k}=\overline{d_{j,k}}$, the functions $b_k$
are real and $b_k(-x)=b_{-k}(x)$. By the decay estimate
\eqref{eq:fourier-decay} and the uniform bound on $|j|$, we have
\begin{equation}\label{eq:translation-decay}
 \|b_k\|_\infty+\|b_k'\|_\infty\le C(1+|k|)^{-1-a}.
\end{equation}
Evaluating \eqref{eq:translation-weights} at $u=0$, $x=0$ and $x=t$,
respectively, we obtain
\begin{equation}\label{eq:boundary}
 \sum_k b_k(x)=1,\qquad b_k(0)=\mathbf1_{\{k=0\}},\qquad
 b_k(t)=
 \begin{cases} p_k,&k\ge1,\\0,&k\le0.\end{cases}
\end{equation}
At $t$, every translation goes to the right by at least $\varepsilon$
before reduction modulo one. At $-t$, the translations go to the left
by symmetry.

With $T_y\nu$ denoting the pushforward of $\nu$ by $x\mapsto x+y$
on $\T$, we define
\[
 \widetilde\mu=\sum_{k\in\Z}T_{k\varepsilon}(b_k\mu)
 =\delta_0+\widetilde\sigma,\qquad
 \widetilde\sigma=\sum_{k\in\Z}T_{k\varepsilon}(b_k\sigma).
\]
By \eqref{eq:translation-decay}, both series converge in total
variation. The measure $\widetilde\mu$ is real and even and has mass
$F(r)$. Although the weights $b_k$ may have either sign, each new
Fourier coefficient is a convex combination of the original ones.
Indeed, by \eqref{eq:translation-weights}, we have
\begin{align}
 \widehat{\widetilde\mu}(n)
 &=\int_{\T}e(nx)\sum_k b_k(x)e(kn\varepsilon)\dd\mu(x)\notag\\
 &=\sum_{|j|\le M}\lambda_j(n\varepsilon)\widehat\mu(n+j)
 \ge0. \label{eq:positive}
\end{align}

We next estimate how much of $\widetilde\sigma$ lies in the enlarged
gap. For $B=\{y:\distT{y}<t+\varepsilon\}$ and
$\xi=\widetilde\sigma|_B$, we claim that
\begin{equation}\label{eq:leak}
 E:=\|\xi\|_{\TV}\le C\varepsilon^a .
\end{equation}
Since $\sigma$ is nonnegative, the triangle inequality for the
total variation of the restricted measure gives
\[
 E\le \int_{\T}\sum_{k\in\Z}|b_k(x)|\,
             \mathbf1_B(x+k\varepsilon)\dd\sigma(x).
\]
By symmetry, it suffices to bound the integrand for $t\le x\le1/2$.
For $k\ge1$, we have $x+k\varepsilon\ge t+\varepsilon$ on the line.
To enter $B$ modulo one, the translated point must reach at least
$1-t-\varepsilon$. Hence $k\varepsilon\ge\eta/2$, and
\eqref{eq:translation-decay} bounds the sum over these indices by
$C\varepsilon^a$.

If $k\le0$ and $x+k\varepsilon\in B$ modulo one, then
$x+k\varepsilon<t+\varepsilon$ on the line, since $x+k\varepsilon\le1/2$.
Since $0\le x-t<(1+|k|)\varepsilon$ and $b_k(t)=0$, the mean value
theorem and \eqref{eq:translation-decay} give
\[
 |b_k(x)|\le C(1+|k|)^{-1-a}\min\{1,(1+|k|)\varepsilon\}.
\]
The sum is at most
\[
 C\varepsilon\sum_{1\le m\le1/\varepsilon}m^{-a}
 +C\sum_{m>1/\varepsilon}m^{-1-a}\le C'\varepsilon^a .
\]
Since $\sigma(\T)=F(r)-1$ is uniformly bounded for $t\in J$,
integration against $\sigma$ yields \eqref{eq:leak}.

We now remove $\xi$ and compensate for the possible loss in each
Fourier coefficient by adding mass at zero. The resulting signed measure
\[
 \mu_*=\widetilde\mu-\xi+E\delta_0
       =(1+E)\delta_0+\widetilde\sigma|_{\T\setminus B}
\]
is positive definite by \eqref{eq:positive} and
$|\widehat\xi(n)|\le E$. Its total mass is at least $F(r)$ because
$\xi(\T)\le E$. Applying Lemma~\ref{lem:sampling} at $s$ gives
\[
 F(s)\ge\frac{F(r)}{1+E},\qquad
 F(r)-F(s)\le F(r)E\le C\varepsilon^a .
\]
\end{proof}

\subsection{Control near the endpoint}

The previous construction uses a positive lower bound for $1/2-t$.
Near $r=2$, we exploit the factor $1-a$ in \eqref{eq:tail}.

\begin{lemma}\label{lem:near-two}
For each $0<b<1$, there are $h>0$ and $C_b$ such that
\[
 0\le F(r)-F(s)\le C_b(r-s)^b\qquad(2\le s<r\le 2+h).
\]
\end{lemma}
\begin{proof}
By continuity, we may restrict attention to rational $r$ and $s$,
writing $u=r-2$, $d=r-s$, $S=F(r)-1$ and $\beta=(2/\pi)\arcsin(1/S)$.
By Proposition~\ref{prop:endpoint}, $S>1$ for small $u>0$ and
\[
 1-\beta=\frac4\pi\arcsin\sqrt{\frac{S-1}{2S}}
 =O(u).
\]
We may therefore choose $h\in(0,1)$ so that $b\le\beta<1$ whenever
$0<u\le h$. To compare the translation length $\varepsilon=1/s-t$
with the distance from $t=1/r$ to $1/2$, we put $L=(1/2-t)/2$ and
compute
\[
 X=\frac{\varepsilon}{L}=\frac{4d}{s u}\le\frac{2d}{u}.
\]
If $X\ge1$, then $u\le2d$ and the quadratic bound at $2$ suffices.

Suppose now that $X<1$. We write the measure from
Lemma~\ref{lem:positive-optimum} as $\delta_0+\nu+\check\nu$, where
$\check\nu$ denotes reflection about zero. The measure $\nu$ consists
of the restriction of $\sigma$ to $[t,1/2)$ and half its atom at $1/2$,
so that $\nu(\T)=S/2$. Using the probabilities in \eqref{eq:tail}
with $a=\beta$, we define $\rho=\sum_{m\ge1}p_m\delta_{m\varepsilon}$
on $\T$.

For $z=\widehat\nu(n)$, we have $2|z|\le S$ and $1+2\Re z\ge0$.
Consequently, $1+2\Re(zw)\ge0$ both for $w=1$ and for $|w|\le1/S$.
By convexity and Lemma~\ref{lem:curve}, the inequality also holds
for $w=G_\beta(n\varepsilon)=\widehat\rho(n)$, since
$\sin(\pi\beta/2)=1/S$. Hence
\[
 \delta_0+\nu*\rho+\check{(\nu*\rho)}
\]
is positive definite.

We truncate $\rho$ at $N=\lfloor L/\varepsilon\rfloor\ge1$, denoting
the resulting measure by $\rho_N$. By \eqref{eq:tail}, the discarded
probability satisfies $\tau\le\mathrm e(1-\beta)X^\beta$.
The two convolutions lose total mass $S\tau$, so adding
$S\tau\delta_0$ restores positive definiteness and the original mass.
The support of $\nu*\rho_N$ lies in $[t+\varepsilon,1/2+L]$.
Since $1/2-L=t+L>t+\varepsilon$, both retained convolutions have
distance at least $1/s$ from zero. Lemma~\ref{lem:sampling} now gives
\[
 F(r)-F(s)\le F(r)S\tau
 \le C u(2d/u)^\beta\le C' d^b .
\]
In the last step, we used $0<d\le u<1$ and $b\le\beta<1$.
\end{proof}

\subsection{The optimal exponent}

\begin{proof}[Proof of Theorem~\ref{thm:uniform}]
For every reduced $p/q\in(2,R]$, we have
\[
 1\le p-2q\le q(R-2).
\]
Thus $q\ge N_R$ and $p\ge2q+1\ge P_R$, with equality in both bounds
at the reduced fraction
\[
 r_*=\frac{2N_R+1}{N_R}=2+\frac1{N_R}\le R.
\]

Let $0<h<R-2$ be as in Lemma~\ref{lem:near-two} with $b=a_R$.
For rational $2\le s<r\le R$ with $r\le2+h$, the desired estimate
\eqref{eq:holder-intro} follows directly from this choice of $h$.
For $r>2+h$, we apply Proposition~\ref{prop:compact-interval} with
\[
 J=[1/R,1/(2+h)],\qquad P=P_R.
\]
Every rational $t\in J$ has order at least $P_R$ by the numerator
bound just proved. Since $1/s-1/r=(r-s)/(rs)\le(r-s)/4$,
we obtain \eqref{eq:holder-intro} in this case as well.
Continuity extends the bound to all real pairs.

Finally, Theorem~\ref{thm:sharp} gives
\[
 F(r_*)-F(r_*-\delta)
 =K^-_{P_R,N_R}\delta^{a_R}+o(\delta^{a_R}),
 \qquad K^-_{P_R,N_R}>0.
\]
For small $\delta>0$, both arguments lie in $[2,R]$, so division by
$\delta^\alpha$ rules out every $\alpha>a_R$.
\end{proof}

\subsection{Local regularity and difference quotients}

For $x>2$, define the local uniform H\"older exponent by
\[
 \mathcal H_{\rm loc}(x)=
 \sup\{\alpha\in(0,1]: F\in C^{0,\alpha}([x-h,x+h])
                     \text{ for some }0<h<x-2\}.
\]
This definition compares all pairs of points in $[x-h,x+h]$.

\begin{corollary}[Local uniform exponents]\label{cor:neighborhood}
For every $x>2$,
\[
 \mathcal H_{\rm loc}(x)=
 \begin{cases}
  1-2/p,&x=p/q,\quad \gcd(p,q)=1,\\
  1,&x\notin\Q .
 \end{cases}
\]
The supremum is attained exactly at the rational points.
\end{corollary}
\begin{proof}
For a reduced rational $x=p/q$, we set $P=p$. For irrational $x$,
we fix $0<\alpha<1$ and choose $P\ge3$ such that $1-2/P\ge\alpha$.
Since only finitely many points of $\T$ have order less than $P$,
we can choose a closed interval $J\subset(0,1/2)$ containing $1/x$
in its interior and avoiding all these points.
Proposition~\ref{prop:compact-interval} and continuity give the uniform
exponent $1-2/P$ on a neighborhood of $x$. At a rational point, the
left expansion in Theorem~\ref{thm:sharp} rules out any larger exponent.
Every nondegenerate interval contains an interior rational point with
infinite left derivative, so no such interval admits a Lipschitz bound.
\end{proof}

At an irrational point, the neighborhood may shrink as $\alpha$
increases to one. The next result shows how much the difference
quotients can oscillate even under these local estimates.

\begin{corollary}\label{cor:baire}
There is a dense $G_\delta$ set $D\subset(2,\infty)\setminus\Q$
such that for each $x\in D$ and each sign $\sigma\in\{-1,1\}$,
\[
 \liminf_{h\downarrow0}\frac{F(x+\sigma h)-F(x)}{\sigma h}=0,
 \qquad
 \limsup_{h\downarrow0}\frac{F(x+\sigma h)-F(x)}{\sigma h}=+\infty .
\]
\end{corollary}
\begin{proof}
Write $Q_\sigma(x,h)=(F(x+\sigma h)-F(x))/(\sigma h)$.
For positive integers $m,n$, let $U^\sigma_{m,n}$ be the set of $x>2$
for which some $0<h<1/n$ satisfies $x+\sigma h>2$ and
$Q_\sigma(x,h)<1/m$. We define $V^\sigma_{m,n}$ in the same way
with $Q_\sigma(x,h)>m$. By continuity, both sets are open.

Fix any open interval in $(2,\infty)$ and a rational $r$ in it.
For all sufficiently small $h>0$, both $r+h$ and $r-h$ lie in the
interval, and \eqref{eq:derivatives} gives
\[
 Q_+(r,h)=Q_-(r+h,h)<1/m,\qquad
 Q_-(r,h)=Q_+(r-h,h)>m.
\]
Since we may choose $h<1/n$, all four sets are dense.
By the Baire category theorem, their intersection over $m,n$ and both
signs remains a dense $G_\delta$ set after we remove the rational
points. On this set, the two limits follow from the defining inequalities
and the nonnegativity of the difference quotients.
\end{proof}

Thus $F$ is nondifferentiable on a dense $G_\delta$ set, although
monotonicity gives differentiability almost everywhere.

\section{Further consequences}\label{sec:consequences}
\subsection{The local behavior of the periodic Tur\'an constant}
Since $h\mapsto1/h$ reverses the direction of approach, the right
expansion for $F$ gives the left expansion for $\Acal$, and conversely.

\begin{corollary}\label{cor:turan-asymptotics}
Let $h_0=q/p\in(0,1/2)$ be a rational number written in lowest terms,
and put $F_0=F(p/q)$ and $\beta_\pm=1\pm2/p$. As $\varepsilon\downarrow0$,
\begin{align}
 \Acal(h_0-\varepsilon)
 &=\Acal(h_0)-D_{p,q}^{+}\varepsilon^{\beta_+}
                         +o(\varepsilon^{\beta_+}),\label{eq:turan-left}\\
 \Acal(h_0+\varepsilon)
 &=\Acal(h_0)+D_{p,q}^{-}\varepsilon^{\beta_-}
                         +o(\varepsilon^{\beta_-}),\label{eq:turan-right}
\end{align}
where
\begin{equation}\label{eq:Dconstants}
 D_{p,q}^{\pm}
 =\frac{(p/q)^{2\beta_\pm}}{F_0^2}K_{p,q}^{\pm}
 =\frac{p^{\,2\pm4/p}\pi^{1/2\pm2/p}\Gamma(1\pm1/p)^2}
 {2F_0^2V_{p,q}\Gamma(1\mp1/p)\Gamma(3/2\pm1/p)}.
\end{equation}
In particular, $A_{\mathrm T,-}'(h_0)=0$ and $A_{\mathrm T,+}'(h_0)=+\infty$.
\end{corollary}
\begin{proof}
For the smaller support, the change in the reciprocal parameter
from $r_0=1/h_0$ is
\[
 \frac1{h_0-\varepsilon}-r_0
 =\frac{\varepsilon}{h_0(h_0-\varepsilon)}
 \sim r_0^2\varepsilon.
\]
By \eqref{eq:real-bridge}, taking reciprocals in \eqref{eq:mainplus}
yields \eqref{eq:turan-left}, since
$(F_0+x)^{-1}=F_0^{-1}-F_0^{-2}x+o(x)$.
For the larger support, $r_0-(h_0+\varepsilon)^{-1}\sim r_0^2\varepsilon$,
so the same argument with \eqref{eq:mainminus} yields
\eqref{eq:turan-right}. The difference-quotient limits follow from
$\beta_+>1$ and $\beta_-<1$.
\end{proof}

Since both reciprocal maps in \eqref{eq:real-bridge} are bi-Lipschitz
on the relevant ranges, the optimal uniform H\"older exponent of
$\Acal$ on $[1/R,1/2)$ is $a_R$. The exponent is unchanged if we
extend $\Acal$ continuously to the endpoint by setting
$\Acal(1/2)=\lim_{h\uparrow1/2}\Acal(h)=1/2$.
Here, the endpoint value refers only to the limit from below.

\subsection{Integer parameters and the five-cycle}

For each integer $m\ge3$, we have $q=1$ and $V_{m,1}=1$, so
the expansions in Theorem~\ref{thm:sharp} reduce to
\begin{align*}
 F(m+\delta)&=m+K_m^+\delta^{1+2/m}+o(\delta^{1+2/m}),\\
 F(m-\delta)&=m-K_m^-\delta^{1-2/m}+o(\delta^{1-2/m}),
\end{align*}
with
\[
 K_m^\pm=
 \frac{\pi^{1/2\pm2/m}\Gamma(1\pm1/m)^2}
 {2\Gamma(1\mp1/m)\Gamma(3/2\pm1/m)}.
\]
For example, $K_3^+\approx1.19007387667066$ and
$K_3^-\approx0.91446391679909$.

At $p/q=5/2$, the inverse of $2$ modulo $5$ is $a=3$, giving
\[
 \rho_1=\frac{\sin(2\pi/5)}{\sin(4\pi/5)}
 =\varphi:=\frac{1+\sqrt5}{2},\qquad
 V_{5,2}=1+3\varphi=\sqrt5\,\varphi^2.
\]
Since $F(5/2)=\sqrt5$, the two expansions are
\begin{align*}
 F(5/2+\delta)&=\sqrt5+H_+\delta^{7/5}+o(\delta^{7/5}),\\
 F(5/2-\delta)&=\sqrt5-H_-\delta^{3/5}+o(\delta^{3/5}),
\end{align*}
where
\begin{align*}
 H_+&=\frac{2^{9/5}\pi^{9/10}\Gamma(6/5)^2}
 {\sqrt5\,\varphi^2\Gamma(4/5)\Gamma(17/10)}
 \approx1.32813945247730,\\
 H_-&=\frac{2^{1/5}\pi^{1/10}\Gamma(4/5)^2}
 {\sqrt5\,\varphi^2\Gamma(6/5)\Gamma(13/10)}
 \approx 0.36190558165713.
\end{align*}
For general $p,q$, the Gamma reflection formula gives
\begin{equation}\label{eq:product}
 K_{p,q}^+K_{p,q}^-
 =\frac{q^4}{V_{p,q}^2}
   \frac{(\pi/p)\cot(\pi/p)}{1-4/p^2}.
\end{equation}

The left expansions at $5/2$ and $3$ give the sharp exponents $3/5$
and $1/3$ on $[2,5/2]$ and $[2,3]$, respectively, by
Theorem~\ref{thm:uniform}.

\subsection{One-sided estimates for Shannon capacity}
For rational $r\ge2$, write $\Ccal(r)=\Theta(E_r)$. The graph order
implies that $\Ccal$ is nondecreasing, and the Lov\'asz bound gives
$\Ccal(r)\le F(r)$ \cite{Lovasz79,DBZ24}. At a point of equality, the
same comparison bounds the right increment from above and the left
deficit from below.

\begin{corollary}\label{cor:capacity}
Suppose $r_0=p/q>2$ is reduced and $\Ccal(r_0)=F(r_0)$. Then, as positive
rational $\delta\downarrow0$,
\begin{align}
 \limsup_{\delta\downarrow0}
 \frac{\Ccal(r_0+\delta)-\Ccal(r_0)}{\delta^{1+2/p}}
 &\le K_{p,q}^+,\label{eq:capacity-right}\\
 \liminf_{\delta\downarrow0}
 \frac{\Ccal(r_0)-\Ccal(r_0-\delta)}{\delta^{1-2/p}}
 &\ge K_{p,q}^-.\label{eq:capacity-left}
\end{align}
The right and left quotients with denominator $\delta$ tend to zero and
$+\infty$, respectively. These conclusions apply to every integer $r_0\ge3$ and to
$r_0=5/2$. At the endpoint,
\begin{equation}\label{eq:capacity-endpoint}
 0\le\Ccal(2+\delta)-2
 \le\frac{\pi^2}{8}\delta^2+O(\delta^3).
\end{equation}
\end{corollary}
\begin{proof}
Monotonicity and equality at the center give
\[
 0\le\Ccal(r_0+\delta)-\Ccal(r_0)
 \le F(r_0+\delta)-F(r_0),
\]
and
\[
 \Ccal(r_0)-\Ccal(r_0-\delta)
 \ge F(r_0)-F(r_0-\delta).
\]
Theorem~\ref{thm:sharp} gives \eqref{eq:capacity-right} and
\eqref{eq:capacity-left}, and the difference-quotient limits follow
from $1-2/p<1<1+2/p$ and $K^-_{p,q}>0$.
At an integer $m\ge3$, the Lov\'asz bound is attained since $E_{m/1}$
is edgeless. At $5/2$, equality follows from $E_{5/2}=C_5$ and
$\Theta(C_5)=\vartheta(C_5)=\sqrt5$ \cite{Lovasz79}.
Finally, $\Ccal(2)=2$, so Proposition~\ref{prop:endpoint} yields
\eqref{eq:capacity-endpoint}.
\end{proof}

The lower bound in \eqref{eq:capacity-left} is compatible with a jump
from the left at a noninteger rational parameter. Determining the leading
terms for capacity would require bounds in the opposite directions.
In particular, these estimates alone do not show that $\Ccal(r)$
tends to $\sqrt5$ as rational $r$ tends to $5/2$ from the left.

\appendix
\section{A numerical check at \texorpdfstring{$7/3$}{7/3}}\label{sec:checks}
Since the inverse of $3$ modulo $7$ is $a=5$, we have $b=2$,
and the two sequences in \eqref{eq:farey} are
\[
 r_n^\pm=\frac{7n\pm5}{3n\pm2},\qquad
 \delta_n^\pm=\left|r_n^\pm-\frac73\right|=\frac1{3(3n\pm2)}.
\]
For each finite $n$, we evaluate the two normalized differences using
\eqref{eq:weights} and \eqref{eq:exacttheta}. The last row gives the
limits computed independently from \eqref{eq:K}.
\begin{center}
\renewcommand{\arraystretch}{1.25}
\begin{tabular}{rcc}
\toprule
$n$ & $\dfrac{F(r_n^+)-F(7/3)}{(\delta_n^+)^{9/7}}$
    & $\dfrac{F(7/3)-F(r_n^-)}{(\delta_n^-)^{5/7}}$\\[4pt]
\midrule
100  & 1.088330054123 & 0.269105259418\\
500  & 1.088845970475 & 0.269032557259\\
2000 & 1.088945289401 & 0.269018851149\\
\midrule
Limit & 1.088978579431 & 0.269014277345\\
\bottomrule
\end{tabular}
\end{center}

\end{document}